\documentclass[12pt]{amsart}
\usepackage{amsmath,amssymb,amsfonts}
\numberwithin{equation}{section}
\usepackage[hidelinks]{hyperref}
\makeatletter
\@namedef{subjclassname@2020}{\textup{2020} Mathematics Subject Classification}
\makeatother

\newtheorem{theorem}{Theorem}[section]
\newtheorem{lemma}[theorem]{Lemma}
\newtheorem{proposition}[theorem]{Proposition}
\newtheorem{corollary}[theorem]{Corollary}

\theoremstyle{definition}

\newtheorem{example}[theorem]{Example}
\newtheorem{remark}[theorem]{Remark}
\newtheorem{question}[theorem]{Question}

\newcommand{\Sph}{\mathbb{S}}
\newcommand{\R}{\mathbb{R}}

\begin{document}

\title{Proper bi-$p$-harmonic submanifolds in spheres}

\author{Xin Zhan}
\address{School of Mathematics and Statistics, Suzhou University of Technology,
Suzhou 215500, P. R. China}
\email{zhanxin\_math@163.com}



\begin{abstract}
We study proper bi-$p$-harmonic submanifolds of unit spheres for $p>1$. We classify the
isoparametric hypersurfaces that give proper examples: they are precisely small hyperspheres
and Clifford hypersurfaces, whose radii are determined explicitly. A minimal submanifold of a
small hypersphere $\Sph^{n-1}(a)\subset\Sph^{n}$ is proper bi-$p$-harmonic in $\Sph^{n}$
exactly when $a^{2}=1-1/p$. At this radius, a submanifold of the ambient sphere with parallel mean curvature vector is proper bi-$p$-harmonic if and only if it is minimal in the hypersphere. We also characterize pseudo-umbilical submanifolds whose parallel mean
curvature vector has norm $(p-1)^{-1/2}$, and consequently determine the equality case of the
known CMC bound for $p\geq2$. For Clifford hypersurfaces, we give a bi-$p$-harmonicity
criterion for products of minimal submanifolds and construct latitude products for $p>2$.
These products have parallel mean curvature and are proper bi-$p$-harmonic in the ambient
sphere without being minimal in the Clifford hypersurface, in contrast with the
small-hypersphere rigidity theorem. The main constructions recover classical biharmonic
examples when $p=2$.
\end{abstract}

\maketitle
\markboth{X. Zhan}{Proper bi-$p$-harmonic submanifolds in spheres}

\section{Introduction}

Let $\phi:M\to N$ be a smooth map between Riemannian manifolds $(M^m,g)$ and $(N^n,h)$.
Denote by $\nabla$ and $\overline{\nabla}$ the Levi-Civita connections of $(M,g)$ and
$(N,h)$, respectively. For $p>1$, the map $\phi$ is called \emph{$p$-harmonic} if it is a
critical point of the $p$-energy functional \cite{Baird-Gudmundsson-1992}
\begin{equation}\label{p-energy}
E_p(\phi)=\int_{\Omega}e_p(\phi)\,dv_g
\end{equation}
for every compact domain $\Omega\subset M$, where $e_p(\phi):=\frac{1}{p}|d\phi|^{p}$ is the
$p$-energy density and $dv_g$ denotes the volume element of $M$. The associated
Euler--Lagrange equation is
\begin{equation}\label{p-tension}
\tau_p(\phi):=\operatorname{div}(|d\phi|^{p-2}d\phi)=0,
\end{equation}
where $\tau_p(\phi)$ is called the \emph{$p$-tension field}. Equivalently,
\begin{equation}\label{p-tension-2}
|d\phi|^{p-2}\tau(\phi)+(p-2)|d\phi|^{p-3}d\phi\big(\operatorname{grad}|d\phi|\big)=0,
\end{equation}
where $\tau(\phi):=\operatorname{tr}_g\nabla d\phi$ is the tension field of $\phi$. For
$p=2$, these definitions reduce to the classical energy functional and harmonic maps.

Cherif introduced bi-$p$-harmonic maps in \cite{Cherif-2018}, where they were called
$p$-biharmonic maps. Since the latter term is used in a different sense in
\cite{Han-2015,Hornung-Moser2014}, we adopt the terminology \emph{bi-$p$-harmonic map}
throughout this paper. A map $\phi:M\to N$ is bi-$p$-harmonic if
it is a critical point of the bi-$p$-energy functional
\begin{equation}\label{bi-p-energy}
E_{2,p}(\phi)=\frac{1}{2}\int_{\Omega}|\tau_p(\phi)|^{2}\,dv_g
\end{equation}
for every compact domain $\Omega\subset M$. Its Euler--Lagrange equation is
$\tau_{2,p}(\phi)=0$, where the \emph{bi-$p$-tension field} is given by
\cite{Cherif-2018,Mouffoki-Cherif-2023}
\begin{align}\label{bi-p-tension}
\tau_{2,p}(\phi)
&=-|d\phi|^{p-2}\operatorname{tr}_g R^N(\tau_p(\phi),d\phi)d\phi\\
&\quad-\operatorname{tr}_g\overline{\nabla}^{\phi}
\Big(|d\phi|^{p-2}\overline{\nabla}^{\phi}\tau_p(\phi)\Big)\nonumber\\
&\quad-(p-2)\operatorname{tr}_g\nabla\Big(\langle\overline{\nabla}^{\phi}\tau_p(\phi),d\phi\rangle
|d\phi|^{p-4}d\phi\Big).\nonumber
\end{align}
Here $R^N$ is the curvature tensor of $N$, defined by
\[
R^N(X,Y)Z=\overline{\nabla}_X\overline{\nabla}_Y Z
-\overline{\nabla}_Y\overline{\nabla}_X Z-\overline{\nabla}_{[X,Y]}Z,
\]
and $\overline{\nabla}^{\phi}$ is the induced connection on the pullback bundle $\phi^{-1}TN$.
Every $p$-harmonic map is bi-$p$-harmonic. A bi-$p$-harmonic map that is not $p$-harmonic is
called \emph{proper bi-$p$-harmonic}.

When $p=2$, bi-$p$-harmonic maps reduce to classical biharmonic maps, whose Euler--Lagrange
equation is \cite{Jiang1986,Jiang2009}
\begin{equation}\label{biharmonic-equation}
\overline{\Delta}^{\phi}\tau(\phi)
+\operatorname{tr}_gR^N\big(d\phi,\tau(\phi)\big)d\phi=0,
\end{equation}
where $\overline{\Delta}^{\phi}$ denotes the rough Laplacian on sections of $\phi^{-1}TN$.
In contrast with the Euclidean setting, unit spheres carry many proper biharmonic
submanifolds. Their systematic study was initiated by Jiang \cite{Jiang1986,Jiang2009}.
Caddeo, Montaldo and Oniciuc classified nonharmonic biharmonic curves and surfaces in
$\Sph^{3}$ \cite[Theorems 3.3 and 4.8]{Caddeo-Montaldo-Oniciuc2001}. In higher dimensions,
they showed that a minimal submanifold of $\Sph^{n-1}(a)$ is proper biharmonic in
$\Sph^{n}$ precisely when $a=1/\sqrt{2}$, and proved an unrestricted inner-minimality
criterion at this radius \cite[Theorems 3.5 and 3.9]{Caddeo-Montaldo-Oniciuc2002}.
They also constructed products of minimal submanifolds and gave a more general product
criterion \cite[Theorems 3.11 and 3.13]{Caddeo-Montaldo-Oniciuc2002}.

For proper biharmonic submanifolds of spheres, Balmu\c{s}, Montaldo and Oniciuc obtained the
CMC estimate $0<|H|\leq1$ and characterized the equality case
\cite[Theorem 2.10]{Balmus-Montaldo-Oniciuc2008}. They also obtained a finite-type
classification in the compact CMC case and classified proper biharmonic hypersurfaces with at
most two distinct principal curvatures
\cite[Theorems 3.1, 4.1 and 4.3]{Balmus-Montaldo-Oniciuc2008}. Their further results include
the codimension-two pseudo-umbilical classification for $m\neq4$ and the rigidity of proper
biharmonic surfaces with parallel mean curvature vector field
\cite[Theorems 5.3 and 5.6]{Balmus-Montaldo-Oniciuc2008}. Related classification and
rigidity results appear in
\cite{Balmus-Montaldo-Oniciuc2008b,Balmus-Montaldo-Oniciuc2010a,
Balmus-Montaldo-Oniciuc2010b,Balmus-Oniciuc2012}. A survey is given in
\cite{Montaldo-Oniciuc2006}.

Mouffoki and Cherif derived the equations characterizing bi-$p$-harmonic submanifolds and
hypersurfaces in space forms \cite{Mouffoki-Cherif-2023}. Their examples include
$\Sph^{m}(\sqrt{1-1/p})$ as a proper bi-$p$-harmonic hypersurface of $\Sph^{m+1}$. In
subsequent work, they obtained rigidity results in nonpositive space forms, a necessary bound
for the mean curvature of CMC proper bi-$p$-harmonic submanifolds of spheres, and a minimality
theorem for bi-$p$-harmonic surfaces in $\R^{3}$ \cite{Mouffoki-Cherif-2026}. Here we focus on
explicit proper examples and classification results in spheres, with particular attention to
higher codimension and to the way in which the classical constructions depend on $p$.

We first classify the proper bi-$p$-harmonic isoparametric hypersurfaces and determine their
radii. We then use small hyperspheres and Clifford hypersurfaces to construct
higher-codimension examples. In the small-hypersphere setting, we obtain a radius criterion, a
rigidity theorem under the parallel mean curvature assumption, and a pseudo-umbilical
characterization. Together with the CMC bound of Mouffoki and Cherif, the last result also
determines the equality case of that bound. For Clifford hypersurfaces, we derive a criterion
for products of minimal submanifolds and construct latitude products for which the
small-hypersphere rigidity statement fails. Comparisons with the classical theorems above are
given after the corresponding results.

The paper is organized as follows. In Section~2 we recall the characterization of
bi-$p$-harmonic submanifolds and hypersurfaces in space forms. Section~3 begins with small
hyperspheres and Clifford hypersurfaces and then classifies the isoparametric examples
(Theorem~\ref{thm:isoparametric}). Section~4 concerns submanifolds of a small hypersphere
$\Sph^{n-1}(a)\subset\Sph^{n}$. It contains the radius criterion
(Theorem~\ref{main-theorem-1}), the rigidity theorem at $a=\sqrt{1-1/p}$
(Theorem~\ref{thm:parallel-equivalence}), the pseudo-umbilical characterization
(Theorem~\ref{thm:pseudo-umbilical-characterization}), and its application to the equality
case of the CMC bound (Corollary~\ref{cor:equality-case}).

Section~5 replaces the small hypersphere by a Clifford hypersurface
$C=\Sph^{k}(a)\times\Sph^{l}(b)\subset\Sph^{n}$. After comparing the relevant second
fundamental forms, we obtain the bi-$p$-harmonicity criterion of
Proposition~\ref{prop:criterion}. We apply it to products of minimal submanifolds of the two
sphere factors (Theorem~\ref{thm:products}) and determine the products contained in a fixed
proper bi-$p$-harmonic Clifford hypersurface (Corollary~\ref{cor:clifford-torus}). An explicit
example with $p=5$ and the general latitude-product family
(Proposition~\ref{prop:latitude-family}) show that the Clifford analogue of
Theorem~\ref{thm:parallel-equivalence} is false. Section~6 contains a concluding discussion
and an open question.

\section{Preliminaries}\label{sec:prelim}

Let $\phi:M\to N$ be an isometric immersion between Riemannian manifolds $(M^m,g)$ and
$(N^n,h)$. The immersion $\phi$ is called a \emph{bi-$p$-harmonic submanifold} if it is a
bi-$p$-harmonic map. Furthermore, a bi-$p$-harmonic submanifold is called \emph{proper} if
it is not $p$-harmonic.

For an isometric immersion, $|d\phi|^{2}=m$ and hence
\[
\tau_{p}(\phi)=m^{(p-2)/2}\tau(\phi).
\]
Consequently, $p$-harmonic isometric immersions are precisely minimal immersions. A proper
bi-$p$-harmonic submanifold is therefore simply a nonminimal bi-$p$-harmonic submanifold.

We denote by $B$, $A$ and $\overrightarrow{H}$ the second fundamental form, the shape
operator and the mean curvature vector field, respectively, while $\nabla^{\perp}$ denotes
the normal connection and $H:=|\overrightarrow{H}|$ is the mean curvature. Let $X$ and $Y$ be
tangent vector fields on $M^m$, and let $\xi$ be a normal vector field. The Gauss and
Weingarten formulas are
\begin{equation}\label{Gauss-Weingarten}
\left\{
\begin{aligned}
&\overline{\nabla}_X Y=\nabla_X Y+B(X,Y),\\
&\overline{\nabla}_X\xi=-A_{\xi}X+\nabla^{\perp}_X\xi.
\end{aligned}
\right.
\end{equation}
The second fundamental form $B$ and the shape operator $A$ are related by
\[
\langle B(X,Y),\xi\rangle=\langle A_{\xi}X,Y\rangle,
\]
where $\langle\cdot,\cdot\rangle$ denotes the metric on $N$.

For a local orthonormal frame $\{e_i\}_{i=1}^{m}$ on $M$, the Laplacian acting on sections
of the normal bundle of $M$ is defined by
\[
\Delta^{\perp}:=\sum_{i=1}^{m}
\bigl(\nabla^{\perp}_{e_i}\nabla^{\perp}_{e_i}
-\nabla^{\perp}_{\nabla_{e_i}e_i}\bigr).
\]
The rough Laplacian acting on sections of the pullback bundle $\phi^{-1}TN$ is defined by
\[
\overline{\Delta}^{\phi}
=-\sum_{i=1}^{m}\bigl(\overline{\nabla}^{\phi}_{e_i}
\overline{\nabla}^{\phi}_{e_i}
-\overline{\nabla}^{\phi}_{\nabla_{e_i}e_i}\bigr).
\]
When no confusion can arise, we write $\overline{\nabla}$ and $\overline{\Delta}$ in place
of $\overline{\nabla}^{\phi}$ and $\overline{\Delta}^{\phi}$, respectively.

When the ambient space is an $n$-dimensional space form $N^n(c)$ of constant curvature $c$,
its curvature tensor satisfies
\[
R^N(X,Y)Z=c\big(\langle Y,Z\rangle X-\langle X,Z\rangle Y\big).
\]

Decomposing equation \eqref{bi-p-tension} into its tangential and normal components gives the
following characterization of bi-$p$-harmonic submanifolds
\cite[Theorem 2.1 and Corollary 2.4\,(\textit{i})]{Mouffoki-Cherif-2023}.

\begin{theorem}\label{thm:submanifold-criterion}
Let $\phi:M^m\to N^n(c)$ be an isometric immersion. Then $\phi$ is bi-$p$-harmonic if and
only if
\begin{equation}\label{bi-p-harmonic-sub-1}
\left\{
\begin{aligned}
&-\Delta^{\perp}\overrightarrow{H}
+\operatorname{tr}_gB\bigl(\cdot,A_{\overrightarrow{H}}(\cdot)\bigr)
-m\bigl(c-(p-2)H^2\bigr)\overrightarrow{H}=0,\\
&2\operatorname{tr}_gA_{\nabla_{(\cdot)}^{\perp}\overrightarrow{H}}(\cdot)
+\left(p-2+\frac{m}{2}\right)\nabla(H^2)=0.
\end{aligned}
\right.
\end{equation}
In particular, if $\phi$ has parallel mean curvature vector field, then $\phi$ is
bi-$p$-harmonic if and only if
\begin{equation}\label{bi-p-harmonic-sub-2}
\operatorname{tr}_gB\bigl(\cdot,A_{\overrightarrow{H}}(\cdot)\bigr)
=m\bigl(c-(p-2)H^2\bigr)\overrightarrow{H}.
\end{equation}
\end{theorem}

For hypersurfaces in $N^{m+1}(c)$, we will use the following characterization, also due to
Mouffoki and Cherif \cite[Theorem 2.3 and Corollary 2.4\,(\textit{ii})]{Mouffoki-Cherif-2023}.

\begin{theorem}\label{thm:hypersurface-criterion}
Let $\phi:M^m\to N^{m+1}(c)$ be an isometric immersion into an $(m+1)$-dimensional space
form of constant curvature $c$, with nowhere vanishing mean curvature. Then $\phi$ is a
bi-$p$-harmonic hypersurface if and only if
\begin{equation}\label{bi-p-harmonic-hyp-1}
\left\{
\begin{aligned}
&-\Delta^{\perp}\overrightarrow{H}
+\bigl(|A|^2+m(p-2)H^2-mc\bigr)\overrightarrow{H}=0,\\
&2A(\nabla H)+\bigl(2(p-2)+m\bigr)H\nabla H=0.
\end{aligned}
\right.
\end{equation}
In particular, if $\phi$ has nonzero constant mean curvature, then $\phi$ is proper bi-$p$-harmonic
if and only if
\begin{equation}\label{bi-p-harmonic-hyp-2}
|A|^2=mc-m(p-2)H^2.
\end{equation}
\end{theorem}

\begin{remark}\label{rem:p2}
For $p=2$, Theorem~\ref{thm:submanifold-criterion} reduces to the classical characterization
of biharmonic submanifolds in space forms \cite{Jiang1986,Jiang2009}, and
equation \eqref{bi-p-harmonic-hyp-2} becomes the CMC criterion $|A|^{2}=m$ in the unit
sphere, which is the starting point of the examples of
\cite{Balmus-Montaldo-Oniciuc2008,Caddeo-Montaldo-Oniciuc2002}. (A minimal hypersurface
satisfies \eqref{bi-p-harmonic-hyp-1} trivially, so the hypothesis that the mean curvature
be nowhere vanishing only serves the derivation of the formula.) We also note that
\cite{Mouffoki-Cherif-2023} assumes $p\geq2$. For an isometric immersion, however,
$|d\phi|^{2}=m$, so the weights in \eqref{bi-p-tension} satisfy
$|d\phi|^{p-2}=m^{(p-2)/2}$ and $|d\phi|^{p-4}=m^{(p-4)/2}$. Consequently, the same
tangential-normal decomposition is valid for every $p>1$, and the arguments below apply
throughout this range.
\end{remark}

Throughout this paper, indices $i,j,k,\dots$ run from $1$ to $m=\dim M$, and the Einstein
summation convention is used unless otherwise stated.

\section{Examples of proper bi-$p$-harmonic hypersurfaces in spheres}

We begin by recalling the following example for every $p>1$ (see
\cite[Example 2.5]{Mouffoki-Cherif-2023}).

\begin{example}\label{ex-3-1}
Consider the hypersphere $\Sph^{m}(a)$ of radius $0<a<1$ in the unit sphere $\Sph^{m+1}$.
Then $\Sph^{m}(a)$ is proper bi-$p$-harmonic in $\Sph^{m+1}$ if and only if
\[
a^2=1-\frac{1}{p}.
\]
Equivalently, $\Sph^{m}\!\left(\sqrt{1-\frac{1}{p}}\right)$ is the only umbilical proper
bi-$p$-harmonic hypersurface of $\Sph^{m+1}$.
\end{example}

\begin{proof}
The hypersurface $\Sph^{m}(a)$ has constant principal curvatures
\[
\lambda_1=\cdots=\lambda_m=\sqrt{\frac{1}{a^2}-1}.
\]
Consequently,
\[
|A|^2=m\left(\frac{1}{a^2}-1\right),
\qquad
H=\sqrt{\frac{1}{a^2}-1}.
\]
Since $0<a<1$, we have $H\neq0$. Substituting these identities into
\eqref{bi-p-harmonic-hyp-2} yields $a^2=1-\frac{1}{p}$. At this radius $H\neq0$, so the
hypersurface is proper.
\end{proof}

\begin{remark}\label{rem:sharp-CMC-bound}
For $p\geq2$, Mouffoki and Cherif proved that every CMC proper bi-$p$-harmonic submanifold
of a unit sphere satisfies $0<H^{2}\leq(p-1)^{-1}$ \cite[Theorem~2.2]{Mouffoki-Cherif-2026}.
Example~\ref{ex-3-1} shows that this bound is sharp already for hypersurfaces. Their proof
also shows that equality forces $\nabla^{\perp}\overrightarrow{H}=0$ and
$A_{\overrightarrow{H}}=H^{2}\operatorname{id}$. In the hypersurface case, this is precisely
the umbilical example above.
\end{remark}

We next consider Clifford hypersurfaces in the unit sphere.

\begin{example}\label{ex-3-2}
For $p>1$, we consider the Clifford hypersurface
$M^m_k:=\Sph^{k}(a)\times\Sph^{m-k}(b)$ in the unit sphere $\Sph^{m+1}$, where
$1\leq k\leq m-1$, $k\neq\frac{m}{2}$, and $a^2+b^2=1$. Then $M^m_k$ is proper
bi-$p$-harmonic in $\Sph^{m+1}$ if and only if
\[
a^2=\frac{m+(p-2)k}{pm},
\qquad
b^2=\frac{m+(p-2)(m-k)}{pm}.
\]
\end{example}

\begin{proof}
A straightforward computation gives the principal curvatures
\[
\lambda_1=\cdots=\lambda_k=\frac{b}{a},
\qquad
\lambda_{k+1}=\cdots=\lambda_m=-\frac{a}{b}.
\]
Consequently,
\[
|A|^2=k\left(\frac{b}{a}\right)^2+(m-k)\left(\frac{a}{b}\right)^2,
\qquad
H=\frac{1}{m}\left(k\,\frac{b}{a}-(m-k)\,\frac{a}{b}\right).
\]
Set $\ell=m-k$, $t=b^2/a^2$ and $D=kt-\ell$. After multiplication by $mt$,
\eqref{bi-p-harmonic-hyp-2} becomes
\begin{equation}\label{g=2}
D\bigl((p-2)D+m(t-1)\bigr)=0.
\end{equation}
The case $D=0$ gives $H=0$ and $t=\ell/k$, or equivalently
$(a^2,b^2)=(k/m,\ell/m)$. This is the minimal, hence $p$-harmonic.

On the remaining case, set
\[
\alpha=m+(p-2)k,\qquad \beta=m+(p-2)\ell.
\]
Both constants are positive for $p>1$, and the second factor in \eqref{g=2} gives
$t=\beta/\alpha$. Since $a^2=1/(1+t)$ and $a^2+b^2=1$, we obtain
\[
a^2=\frac{\alpha}{\alpha+\beta}=\frac{\alpha}{pm},
\qquad
b^2=\frac{\beta}{\alpha+\beta}=\frac{\beta}{pm}.
\]
Moreover, in this case $D=m(k-\ell)/\alpha$. Thus $H=D/(m\sqrt{t})$ is nonzero precisely
when $k\neq\ell$, which holds by assumption. This proves the claim.
\end{proof}

\begin{remark}\label{rem:2-3}
The proper bi-$p$-harmonic hypersurface
\[
\begin{aligned}
&\Sph^{k}\!\left(\sqrt{\frac{m+(p-2)k}{pm}}\right)\\
&\qquad{}\times
\Sph^{m-k}\!\left(\sqrt{\frac{m+(p-2)(m-k)}{pm}}\right),
\qquad k\neq\frac{m}{2},
\end{aligned}
\]
is not totally umbilical in $\Sph^{m+1}$, whereas the hypersphere
$\Sph^{m}\!\left(\sqrt{1-\frac{1}{p}}\right)$ is totally umbilical. For $p=2$,
Examples~\ref{ex-3-1} and \ref{ex-3-2} specialize to the classical proper biharmonic
examples given by the hypersphere $\Sph^{m}(1/\sqrt{2})$ \cite{Jiang1986,Jiang2009} and the
Clifford hypersurface \cite{Caddeo-Montaldo-Oniciuc2002}
\[
\Sph^{k}(1/\sqrt{2})\times\Sph^{m-k}(1/\sqrt{2}),
\qquad 1\leq k\leq m-1,\quad k\neq m/2.
\]
The classification of proper biharmonic hypersurfaces
of spheres with at most two distinct principal curvatures was given in
\cite[Theorem 4.3]{Balmus-Montaldo-Oniciuc2008}.
\end{remark}

We now classify proper bi-$p$-harmonic hypersurfaces within the isoparametric category.
\begin{theorem}\label{thm:isoparametric}
Let $p>1$, and let $M^m\subset\Sph^{m+1}$ be a connected isoparametric hypersurface with
$g$ distinct principal curvatures. Then $M^m$ is proper bi-$p$-harmonic in $\Sph^{m+1}$ if
and only if one of the following holds:
\begin{enumerate}
\item[(i)] $g=1$ and $M^m$ is an open part of the small hypersphere
\[
\Sph^m\bigl(\sqrt{1-1/p}\bigr)
\qquad\text{(Example~\ref{ex-3-1});}
\]
\item[(ii)] $g=2$ and $M^m$ is an open part of a Clifford hypersurface
\[
\Sph^{k}(a)\times\Sph^{m-k}(b),
\]
with $k\neq m/2$ and $a^2,b^2$ as in Example~\ref{ex-3-2}.
\end{enumerate}
If $g\in\{3,4,6\}$, then $M^m$ is never proper bi-$p$-harmonic in $\Sph^{m+1}$.
\end{theorem}

\begin{proof}
Since $M^m$ is isoparametric, $H$ and $|A|^2$ are constant. If $H=0$ then $M^m$ is minimal and hence
$p$-harmonic. From now on we may assume $H\neq0$.
By the theory of isoparametric hypersurfaces $g\in\{1,2,3,4,6\}$, and after a suitable
choice of the unit normal, the principal curvatures are
$$\lambda_j=\cot\bigl(\theta+(j-1)\pi/g\bigr),\quad j=1,\dots,g,$$
with constant multiplicities
$m_j$ \cite{Munzner}. We use the identities
\[
\sum_{j=0}^{g-1}\cot\Bigl(\theta+\frac{j\pi}{g}\Bigr)=g\cot(g\theta),
\qquad
\sum_{j=0}^{g-1}\cot^2\Bigl(\theta+\frac{j\pi}{g}\Bigr)=g^2\csc^2(g\theta)-g .
\]

For \(g=1\), let \(M^m\) be an open part of the small hypersphere \(\Sph^m(a)\). Then \(|A|^2=mH^2\), and \eqref{bi-p-harmonic-hyp-2} reduces to \(p=1+1/H^2\), or equivalently \(a^2=1-1/p\). Hence \(M^m\) is an open part of \(\Sph^m\bigl(\sqrt{1-1/p}\bigr)\) (Example~\ref{ex-3-1}).

For \(g=2\), let \(M^m\) be an open part of the Clifford hypersurface
\[
\Sph^{k}(a)\times\Sph^{m-k}(b),
\]
where
\[
\lambda_1=\frac{b}{a},\quad m_1=k,\qquad
\lambda_2=-\frac{a}{b},\quad m_2=m-k.
\]
By the factorization in Example~\ref{ex-3-2}, the proper case exists only for
$k\neq m-k$, and in that case $M^m$ is proper bi-$p$-harmonic in $\Sph^{m+1}$ if and
only if $a^2$ and $b^2$ have the stated values.

For $g=3$, M\"unzner's theorem gives $m_1=m_2=m_3=m/3$, so
$H=\cot(3\theta)$ and $|A|^2=\frac m3\bigl(9\csc^2(3\theta)-3\bigr)
=m\bigl(3\csc^2(3\theta)-1\bigr)$. Substituting these into \eqref{bi-p-harmonic-hyp-2} yields
$p=-1/\cos^2(3\theta)<0$.

For $g=6$ we have $m_1=\dots=m_6=m/6$,
$H=\cot(6\theta)$ and $|A|^2=m\bigl(6\csc^2(6\theta)-1\bigr)$, whence
$p=-4/\cos^2(6\theta)<0$.

For $g=4$ the multiplicities are $(m_1,m_2,m_1,m_2)$ with $m_1,m_2\ge1$ and
$m_1+m_2=m/2$. Setting $y=\cot\theta$, the principal curvatures are
\[
y,\qquad \frac{y-1}{y+1},\qquad -\frac1y,\qquad -\frac{y+1}{y-1},
\]
and a direct simplification of \eqref{bi-p-harmonic-hyp-2} gives
\[
p=-\,\frac{2m_1m_2\,(y^2+1)^4}
{\bigl(m_1(y^2-1)^2-4m_2y^2\bigr)^2}\le 0
\]
(when the denominator vanishes, $H=0$).

Hence for $g\in\{3,4,6\}$ there is no proper
bi-$p$-harmonic hypersurface for any $p>1$.
\end{proof}

\begin{remark}\label{rem:iiu}
For $p=2$ Theorem~\ref{thm:isoparametric} reduces to the classification of biharmonic
isoparametric hypersurfaces of spheres of Ichiyama, Inoguchi and Urakawa
\cite{Ichiyama-Inoguchi-Urakawa2009,Ichiyama-Inoguchi-Urakawa2010}: a biharmonic isoparametric hypersurface of $\Sph^{m+1}$ is either a small hypersphere $\Sph^m(1/\sqrt2)$, or a Clifford torus
$\Sph^k(1/\sqrt2)\times\Sph^{m-k}(1/\sqrt2)$ with $k\neq m-k$, or minimal. 
\end{remark}

\section{Proper bi-$p$-harmonic submanifolds in spheres of codimension at least two}

\begin{lemma}\label{lem:mean-curvature-hypersphere}
Let $\iota:\Sph^{n-1}(a)\hookrightarrow\Sph^{n}$ be the canonical inclusion of the
hypersphere of radius $a\in(0,1)$ into the unit sphere $\Sph^{n}$. Let $\nu\in\R^{n+1}$ be
a constant unit vector such that
$\Sph^{n-1}(a)=\{x\in\Sph^{n}\mid\langle x,\nu\rangle=\sqrt{1-a^2}\}$, where
$\langle\cdot,\cdot\rangle$ denotes the standard Euclidean inner product on $\R^{n+1}$. Let
$\eta$ be the inward-pointing unit normal vector field of $\Sph^{n-1}(a)$ in $\Sph^{n}$
satisfying $\langle\eta,\nu\rangle>0$. If $\phi:M^m\hookrightarrow\Sph^{n-1}(a)$ is a
minimal immersion, then $M^m$ is a pseudo-umbilical submanifold of $\Sph^{n}$ with parallel
mean curvature vector field $\overrightarrow{H}$, given by
\[
\overrightarrow{H}=\frac{\sqrt{1-a^2}}{a}\eta.
\]
\end{lemma}

\begin{proof}
Let $x=\iota\circ\phi:M^m\to\Sph^{n}$ be the isometric immersion of $M^m$ into $\Sph^{n}$,
and let $\overline{\nabla}$ be the Levi-Civita connection of $\Sph^{n}$. By the composition
formula for the tension field and the minimality of $M^m$ in $\Sph^{n-1}(a)$, the mean
curvature vector $\overrightarrow{H}$ of $M^m$ in $\Sph^{n}$ is determined by the
vector-valued second fundamental form $B^{\iota}$ of $\iota$:
\begin{equation}\label{eq:H-via-II}
\overrightarrow{H}=\frac{1}{m}\sum_{i=1}^{m}B^{\iota}(e_i,e_i).
\end{equation}
The second fundamental form of the totally umbilical hypersurface $\Sph^{n-1}(a)$ in
$\Sph^{n}$ is
\begin{equation}\label{eq:II-umbilic}
B^{\iota}(X,Y)=\langle\overline{\nabla}_X Y,\eta\rangle\eta
=-\langle Y,\overline{\nabla}_X\eta\rangle\eta
\end{equation}
for any tangent vectors $X,Y\in TM^m$.

The inward unit normal $\eta$ is given by
$\eta=\frac{\nu-\sqrt{1-a^2}\,x}{a}$. Taking its covariant derivative along any tangent
vector $X\in TM^m\subseteq T\Sph^{n-1}(a)$ yields
\begin{equation}\label{ETA}
\overline{\nabla}_X\eta
=\frac{1}{a}\overline{\nabla}_X(\nu-\sqrt{1-a^2}x)
=-\frac{\sqrt{1-a^2}}{a}\overline{\nabla}_Xx.
\end{equation}
Since $x$ is the position map and $X$ is tangent to $\Sph^{n}$, we have $\overline{\nabla}_Xx=X$.
Substituting this identity into \eqref{ETA} gives
\begin{equation}\label{eta}
\overline{\nabla}_X\eta=-\frac{\sqrt{1-a^2}}{a}X.
\end{equation}
Consequently, \eqref{eq:II-umbilic} reduces to
\begin{equation}
B^{\iota}(X,Y)=\frac{\sqrt{1-a^2}}{a}\langle X,Y\rangle\eta.
\end{equation}
Substituting this expression into \eqref{eq:H-via-II}, we obtain
\begin{equation}
\overrightarrow{H}
=\frac{1}{m}\sum_{i=1}^{m}\frac{\sqrt{1-a^2}}{a}
\langle e_i,e_i\rangle\eta
=\frac{\sqrt{1-a^2}}{a}\eta.
\end{equation}

We now verify the pseudo-umbilicality and the parallelism of $\overrightarrow{H}$. By
\eqref{eta} and the Weingarten formula $\overline{\nabla}_X\eta=-A_{\eta}(X)$, where $A_{\eta}$
denotes the shape operator of $M^m$ in $\Sph^{n}$ with respect to $\eta$, we obtain
$A_{\eta}=\frac{\sqrt{1-a^2}}{a}\operatorname{id}$. Hence
\[
A_{\overrightarrow{H}}
=\frac{\sqrt{1-a^2}}{a}A_{\eta}
=\frac{1-a^2}{a^2}\operatorname{id},
\]
which shows that $M^m$ is pseudo-umbilical in $\Sph^{n}$.

Finally, the normal connection of $M^m$ in $\Sph^{n}$ satisfies
$\overline{\nabla}^{\perp}_X\eta=(\overline{\nabla}_X\eta)^{\perp}$, where $(\cdot)^{\perp}$ denotes
orthogonal projection onto the normal bundle of $M^m$ in $\Sph^{n}$. It follows from
\eqref{eta} that $\overline{\nabla}^{\perp}_X\eta=0$. Since $\overrightarrow{H}=\frac{\sqrt{1-a^2}}{a}\,\eta$, we obtain
\[
\overline{\nabla}^{\perp}_X\overrightarrow{H}
=\frac{\sqrt{1-a^2}}{a}\overline{\nabla}^{\perp}_X\eta=0.
\]
Thus, the mean curvature vector field $\overrightarrow{H}$ is parallel along $M^m$ in
$\Sph^{n}$.
\end{proof}

\begin{theorem}\label{main-theorem-1}
A minimal submanifold $M^m$ of $\Sph^{n-1}(a)\subset\Sph^{n}$ with $0<a<1$ is proper
bi-$p$-harmonic in $\Sph^{n}$ if and only if $a=\sqrt{1-\frac{1}{p}}$.
\end{theorem}

\begin{proof}
By Lemma~\ref{lem:mean-curvature-hypersphere}, $M^m$ is a pseudo-umbilical submanifold of
$\Sph^{n}$ with parallel mean curvature vector field
$\overrightarrow{H}=\frac{\sqrt{1-a^2}}{a}\eta$. Since $0<a<1$, we have
$\overrightarrow{H}\neq0$, and hence $M^m$ is not $p$-harmonic. By
\eqref{bi-p-harmonic-sub-2}, $M^m$ is bi-$p$-harmonic if and only if
\begin{equation}\label{2-p-equation}
\operatorname{tr}_gB\bigl(\cdot,A_{\overrightarrow{H}}(\cdot)\bigr)
=m\bigl(1-(p-2)H^2\bigr)\overrightarrow{H}.
\end{equation}
Using the pseudo-umbilical condition $A_{\overrightarrow{H}}=H^2\operatorname{id}$ and
$\operatorname{tr}_gB=m\overrightarrow{H}$, we see that the left-hand side of
\eqref{2-p-equation} is $mH^2\overrightarrow{H}$. Substituting this expression into
\eqref{2-p-equation} yields
\[
m\bigl((p-1)H^2-1\bigr)\overrightarrow{H}=0.
\]
Since $H^2=\frac{1-a^2}{a^2}$ and $\overrightarrow{H}\neq0$, this equation is equivalent to
\[
(p-1)\frac{1-a^2}{a^2}-1=0,
\]
which gives $a=\sqrt{1-\frac{1}{p}}$. This proves the desired equivalence.
\end{proof}

\begin{theorem}\label{thm:parallel-equivalence}
Let $M^m$ be a submanifold of
$\Sph^{n-1}\!\left(\sqrt{1-\frac{1}{p}}\right)\subseteq\Sph^{n}$ with parallel mean
curvature vector field in $\Sph^{n}$. Then $M^m$ is proper bi-$p$-harmonic in $\Sph^{n}$ if
and only if it is minimal in $\Sph^{n-1}\!\left(\sqrt{1-\frac{1}{p}}\right)$.
\end{theorem}

\begin{proof}
Sufficiency follows directly from Theorem~\ref{main-theorem-1}. It therefore suffices to
prove necessity.

Let $R=\sqrt{1-\frac{1}{p}}$. We denote by $\overrightarrow{H}$ the mean curvature vector of
$M^m$ in $\Sph^{n}$. Then $\overrightarrow{H}=\overrightarrow{H}_0+\overrightarrow{h}$,
where $\overrightarrow{H}_0$ is the mean curvature vector of $M^m$ in $\Sph^{n-1}(R)$ and
$\overrightarrow{h}$ is the mean curvature vector of $\Sph^{n-1}(R)$ in $\Sph^{n}$.

By Example~\ref{ex-3-1}, the hypersphere $\Sph^{n-1}(R)$ is totally umbilical in $\Sph^{n}$
with parallel mean curvature vector $\overrightarrow{h}$. Moreover,
\[
h=|\overrightarrow{h}|
=\frac{\sqrt{1-R^2}}{R}
=\sqrt{\frac{1}{p-1}}.
\]
Since $M^m$ has parallel mean curvature vector field in $\Sph^{n}$, identity
\eqref{bi-p-harmonic-sub-2} applies. Thus, $M^m$ is bi-$p$-harmonic if and only if
\begin{equation}\label{2-p-equation-2}
\operatorname{tr}_gB\bigl(\cdot,A_{\overrightarrow{H}}(\cdot)\bigr)
=m\bigl(1-(p-2)H^2\bigr)\overrightarrow{H}.
\end{equation}
For any vector field $X$ tangent to $M^m$, the shape operator decomposes as
$$A_{\overrightarrow{H}}X=A_{\overrightarrow{H}_0}X+A_{\overrightarrow{h}}X,$$
where
$A_{\overrightarrow{h}}=h^2\operatorname{id}$.

Taking the inner product of both sides of \eqref{2-p-equation-2} with
$\overrightarrow{h}$ gives
\begin{equation}\label{inner-product}
\left\langle\operatorname{tr}_gB\bigl(\cdot,A_{\overrightarrow{H}}(\cdot)\bigr),
\overrightarrow{h}\right\rangle
=m\bigl(1-(p-2)H^2\bigr)
\langle\overrightarrow{H},\overrightarrow{h}\rangle.
\end{equation}
The left-hand side of \eqref{inner-product} reduces to
\begin{align*}
\left\langle\operatorname{tr}_gB\bigl(\cdot,A_{\overrightarrow{H}}(\cdot)\bigr),
\overrightarrow{h}\right\rangle
&=\left\langle\operatorname{tr}_gB\bigl(\cdot,A_{\overrightarrow{h}}(\cdot)\bigr),
\overrightarrow{h}\right\rangle
+\left\langle\operatorname{tr}_gB\bigl(\cdot,A_{\overrightarrow{H}_0}(\cdot)\bigr),
\overrightarrow{h}\right\rangle\\
&=h^2\langle\operatorname{tr}_gB,\overrightarrow{h}\rangle
+\langle\operatorname{tr}_gB(\cdot,\cdot),\overrightarrow{H}_0\rangle h^2\\
&=mh^2\langle\overrightarrow{H}_0+\overrightarrow{h},\overrightarrow{h}\rangle
+m\langle\overrightarrow{H},\overrightarrow{H}_0\rangle h^2\\
&=mh^4+mh^2|\overrightarrow{H}_0|^2
=mh^2H^2.
\end{align*}
Here we have used $\overrightarrow{H}=\overrightarrow{H}_0+\overrightarrow{h}$, $A_{\overrightarrow{h}}=h^2\operatorname{id}$,
$\operatorname{tr}_gB=m\overrightarrow{H}$ and the orthogonality relation
$\langle\overrightarrow{H}_0,\overrightarrow{h}\rangle=0$.

For the right-hand side of \eqref{inner-product}, the identity
$\langle\overrightarrow{H},\overrightarrow{h}\rangle=h^2$ gives
\[
m\bigl(1-(p-2)H^2\bigr)h^2.
\]
Equating the two sides and dividing by $mh^2$, with $h>0$, we obtain
\[
H^2=1-(p-2)H^2.
\]
Thus, $H^2=\frac{1}{p-1}$. Since
$H^2=h^2+|\overrightarrow{H}_0|^2$ and $h^2=\frac{1}{p-1}$, it follows that
$|\overrightarrow{H}_0|^2=0$. Therefore, $\overrightarrow{H}_0=0$, which means that $M^m$
is minimal in $\Sph^{n-1}(R)$. Moreover, the mean curvature vector of $M^m$ in $\Sph^{n}$
is then $\overrightarrow{h}\neq0$, so $M^m$ is proper. This completes the proof.
\end{proof}

\begin{remark}\label{rem:small-hypersphere-classics}
For $p=2$, Theorem~\ref{main-theorem-1} is precisely
\cite[Theorem 3.5]{Caddeo-Montaldo-Oniciuc2002}, and
Theorem~\ref{thm:parallel-equivalence} treats the parallel-mean-curvature case of
\cite[Theorem 3.9]{Caddeo-Montaldo-Oniciuc2002}. The latter classical result requires no
parallelism hypothesis: a biharmonic submanifold of $\Sph^{n}$ contained in
$\Sph^{n-1}(1/\sqrt{2})$ is minimal in that hypersphere. Our bi-$p$-harmonic statement does
not assert this unrestricted analogue. 
\end{remark}

\begin{theorem}\label{thm:pseudo-umbilical-characterization}
Let $M^m$ be a pseudo-umbilical submanifold of $\Sph^{n}$ with parallel mean curvature
vector field of norm $\sqrt{\frac{1}{p-1}}$. Then each connected component of $M^m$ is a
minimal submanifold of a hypersphere
$\Sph^{n-1}\!\left(\sqrt{1-\frac{1}{p}}\right)\subset\Sph^{n}$, and $M^m$ is proper
bi-$p$-harmonic in $\Sph^{n}$.
\end{theorem}

\begin{proof}
Let $\overrightarrow{H_1}$ denote the mean curvature vector field of $M^m$ in the ambient
Euclidean space $\R^{n+1}$. For any point $x\in M^m$, the relation between
$\overrightarrow{H_1}$ and the mean curvature vector $\overrightarrow{H}$ of $M^m$ in
$\Sph^{n}$ is
\[
\overrightarrow{H_1}=\overrightarrow{H}-x.
\]
For any vector field \(X\) tangent to \(M^m\), the Weingarten formula gives
\begin{equation}\label{G-W-1}
\nabla^{\R^{n+1}}_X\overrightarrow{H_1}
=-\tilde{A}_{\overrightarrow{H_1}}(X)
+\tilde{\nabla}^{\perp}_X\overrightarrow{H_1},
\end{equation}
where \(\tilde{A}\) and \(\tilde{\nabla}^{\perp}\) are the shape operator and the normal connection of \(M^m\) in \(\R^{n+1}\), respectively. On the other hand,
\begin{align}
\nabla^{\R^{n+1}}_X\overrightarrow{H_1}
&=\nabla^{\R^{n+1}}_X\overrightarrow{H}
-\nabla^{\R^{n+1}}_Xx\label{G-W-2}\\
&=\left(\nabla^{\Sph^{n}}_X\overrightarrow{H}
-\langle X,\overrightarrow{H}\rangle x\right)
-\nabla^{\R^{n+1}}_Xx\nonumber\\
&=-A_{\overrightarrow{H}}(X)
+\nabla^{\perp}_X\overrightarrow{H}-X.\nonumber
\end{align}
Here \(A\) and \(\nabla^{\perp}\) are the shape operator and the normal connection of \(M^m\) in \(\Sph^{n}\).

By hypothesis, $\nabla^{\perp}\overrightarrow{H}=0$ and
$A_{\overrightarrow{H}}=H^2\operatorname{id}$, where
\[
H=|\overrightarrow{H}|=\sqrt{\frac{1}{p-1}}.
\]
Combining \eqref{G-W-1} with \eqref{G-W-2} yields
\[
\tilde{\nabla}^{\perp}\overrightarrow{H_1}=0
\quad\text{and}\quad
\tilde{A}_{\overrightarrow{H_1}}
=A_{\overrightarrow{H}}+\operatorname{id}
=\left(\frac{1}{p-1}+1\right)\operatorname{id}
=\frac{p}{p-1}\operatorname{id}.
\]

Now define $\Psi\in C^{\infty}(M^m;\R^{n+1})$ by
\[
\Psi=x+\frac{p-1}{p}\overrightarrow{H_1}.
\]
Differentiating $\Psi$ along any tangent vector field $X$ gives
\[
X(\Psi)=\nabla^{\R^{n+1}}_Xx
+\frac{p-1}{p}\nabla^{\R^{n+1}}_X\overrightarrow{H_1}
=X+\frac{p-1}{p}\left(-\frac{p}{p-1}X\right)=0.
\]
Thus, $\Psi$ is constant on each connected component of $M^m$. We now restrict to one such
component, which we continue to denote by $M^m$.

Since $\langle\overrightarrow{H},x\rangle=0$, we have
\[
|\overrightarrow{H_1}|^2
=\langle\overrightarrow{H}-x,\overrightarrow{H}-x\rangle
=|\overrightarrow{H}|^2+|x|^2
=\frac{1}{p-1}+1
=\frac{p}{p-1}.
\]
Therefore,
\[
|x-\Psi|^2
=\left|\frac{p-1}{p}\overrightarrow{H_1}\right|^2
=\left(\frac{p-1}{p}\right)^2\frac{p}{p-1}
=\frac{p-1}{p}
=1-\frac{1}{p}.
\]
It follows that $M^m$ is contained in the Euclidean hypersphere
$\Sph_R^n(\Psi)\subset\R^{n+1}$ centered at $\Psi$ with radius $R=\sqrt{1-\frac{1}{p}}$.
Moreover,
\[
\Psi=\frac{1}{p}x+\frac{p-1}{p}\overrightarrow{H},
\qquad
|\Psi|^2=\frac{1}{p},
\qquad
\langle x,\Psi\rangle=\frac{1}{p}.
\]
Hence the intersection $\Sph^{n}\cap\Sph_R^n(\Psi)$ is a hypersphere $\Sph^{n-1}(R)$ in
$\Sph^{n}$.

Denote the small hypersphere $\Sph^{n}\cap\Sph_R^n(\Psi)$ by $Q$, and let
$\overrightarrow{h}_Q$ be its mean curvature vector field in $\Sph^{n}$. Since $Q$ has radius
$R=\sqrt{1-1/p}$, we have
\[
|\overrightarrow{h}_Q|^2=\frac{1-R^2}{R^2}=\frac1{p-1}.
\]
If $\overrightarrow{H}_{M/Q}$ denotes the mean curvature vector field of $M^m$ in $Q$, then
\[
\overrightarrow{H}=\overrightarrow{H}_{M/Q}+\overrightarrow{h}_Q,
\qquad
\overrightarrow{H}_{M/Q}\perp\overrightarrow{h}_Q.
\]
By hypothesis, $|\overrightarrow{H}|^2=1/(p-1)$. Comparing norms therefore gives
$\overrightarrow{H}_{M/Q}=0$. Thus the component under consideration is minimal in $Q$.
Applying Theorem~\ref{main-theorem-1} to each connected component shows that $M^m$ is proper
bi-$p$-harmonic in $\Sph^{n}$.
\end{proof}

For $p\geq2$, this characterization also settles the equality case of the CMC bound recalled
in Remark~\ref{rem:sharp-CMC-bound}.

\begin{corollary}\label{cor:equality-case}
Let $p\geq2$, and let $M^m$ be a CMC proper bi-$p$-harmonic submanifold of $\Sph^{n}$ with
$H^2=(p-1)^{-1}$. Then each connected component of $M^m$ is a minimal submanifold of a
hypersphere $\Sph^{n-1}(\sqrt{1-1/p})\subset\Sph^{n}$.
\end{corollary}

\begin{proof}
In the equality case, the proof of
\cite[Theorem~2.2]{Mouffoki-Cherif-2026} gives
$\nabla^{\perp}\overrightarrow{H}=0$ and
$A_{\overrightarrow{H}}=H^2\operatorname{id}$. Thus $M^m$ is pseudo-umbilical and has
parallel mean curvature vector field of norm $(p-1)^{-1/2}$. The conclusion follows from
Theorem~\ref{thm:pseudo-umbilical-characterization}.
\end{proof}

\begin{remark}\label{rem:4-4}
For $p=2$, Theorem~\ref{thm:pseudo-umbilical-characterization} recovers
\cite[Theorem 3.4]{Caddeo-Montaldo-Oniciuc2002}. Together with the CMC bound of Mouffoki and
Cherif, Corollary~\ref{cor:equality-case} also recovers the full statement of
\cite[Theorem 2.10]{Balmus-Montaldo-Oniciuc2008}. 
\end{remark}

\section{Submanifolds contained in Clifford hypersurfaces}\label{sec:clifford}

We now replace the small hypersphere of Section~4 by a Clifford hypersurface
\[
C=C_{k,l}(a,b):=\Sph^{k}(a)\times\Sph^{l}(b)\subset\Sph^{n},
\]
where $k,l\geq1$, $k+l=n-1$, and $a,b>0$ satisfy $a^2+b^2=1$. Throughout this section we set $N:=k+l=n-1$. Points of $\R^{n+1}=\R^{k+1}\times\R^{l+1}$ are written as $(x',x'')$, so that
\[
C=\{(au,bv)\mid u\in\Sph^k\subset\R^{k+1},\ v\in\Sph^l\subset\R^{l+1}\}.
\]
Let $E_1:=T\Sph^k(a)$ and $E_2:=T\Sph^l(b)$, so that $TC=E_1\oplus E_2$, and let $\eta$ be the unit normal vector field of $C$ in $\Sph^n$.

\begin{lemma}\label{lem:clifford-geometry}
Choose $\eta$ so that the shape operator $A^C_\eta$ of $C$ in $\Sph^n$ satisfies
\[
A^C_\eta\!\big|_{E_1}=\lambda_1\operatorname{id},
\qquad
A^C_\eta\!\big|_{E_2}=\lambda_2\operatorname{id},
\qquad
\lambda_1=\frac{b}{a},\quad \lambda_2=-\frac{a}{b}.
\]
Then $\lambda_1\lambda_2=-1$ and
\[
|A_C|^2=k\frac{b^2}{a^2}+l\frac{a^2}{b^2},
\qquad
H_C=\frac{1}{N}\left(k\frac{b}{a}-l\frac{a}{b}\right)
=\frac{k-Na^2}{Nab}.
\]
In particular, $C$ is minimal in $\Sph^n$ if and only if $a^2=k/N$, and $C$ is proper bi-$p$-harmonic in $\Sph^n$ if and only if $k\neq l$ and
\[
a^2=\frac{N+(p-2)k}{pN},
\qquad
b^2=\frac{N+(p-2)l}{pN}.
\]
\end{lemma}

\begin{proof}
The principal curvatures are $b/a$ and $-a/b$, with multiplicities $k$ and $l$, respectively,
as in Example~\ref{ex-3-2}. Here $H_C$ denotes the mean curvature scalar of $C$ in $\Sph^n$.
The identities for $|A_C|^2$ and $H_C$ follow immediately. The minimality and proper
bi-$p$-harmonicity assertions then follow from \eqref{bi-p-harmonic-hyp-2} and
Example~\ref{ex-3-2} with $m=N$.
\end{proof}

For a submanifold \(M^m\subset C\), we denote by
\[
S:=P_{TM}\circ A^C_\eta\big|_{TM}
\]
the tangential compression of \(A^C_\eta\) to \(TM\). Then \(S\) is a smooth endomorphism field of \(TM\). Thus,
\[
\langle SX,Y\rangle=\langle A^C_\eta X,Y\rangle
\qquad (X,Y\in TM).
\]
In general, \(A^C_\eta\) need not preserve \(TM\). When \(A^C_\eta(TM)\subseteq TM\), the operator \(S\) is simply the restriction \(A^C_\eta|_{TM}\).

As in Section~4, we write $\overrightarrow{H}_0$ and $\overrightarrow{H}$ for the mean curvature vectors of $M$ in $C$ and in $\Sph^n$, respectively. We also set
\[
B_0:=B^{M/C},\qquad B:=B^{M/\Sph^n},\qquad A_\xi:=A^{M/\Sph^n}_\xi .
\]
The following comparison formulas of the second fundamental forms will be used repeatedly.

\begin{lemma}\label{lem:comparison}
Let $M^m\hookrightarrow C$ be an isometric immersion. Then:
\begin{enumerate}
\item[(i)] for all $X,Y\in TM$,
\[
B(X,Y)=B_0(X,Y)+\langle A^C_\eta X,Y\rangle\,\eta;
\]
\item[(ii)] if $\xi=\xi_0+f\eta$, with $\xi_0$ normal to $M$ in $C$ and $f\in C^\infty(M)$, then
\[
A_\xi=A^{M/C}_{\xi_0}+fS,
\qquad\text{in particular,}\qquad A_\eta=S;
\]
\item[(iii)] for every $X\in TM$,
\[
\overline{\nabla}^{\perp}_X\eta=-(A^C_\eta X)^{\perp_C},
\]
where $(\cdot)^{\perp_C}$ denotes the component normal to $M$ in $C$. In particular, $A^C_\eta(TM)\subseteq TM$ if and only if $\eta$ is parallel in the normal bundle of $M$ in $\Sph^n$;
\item[(iv)] the mean curvature vectors satisfy
\[
\overrightarrow{H}=\overrightarrow{H}_0+\tau\eta,
\qquad
\tau:=\frac{1}{m}\operatorname{tr}_gS.
\]
In particular, if $M$ is minimal in $C$, then $\overrightarrow{H}=\tau\eta$.
\end{enumerate}
\end{lemma}

\begin{proof}
Assertion (i) is the Gauss formula for the composition $M\hookrightarrow C\hookrightarrow\Sph^n$. For (ii), we compute
\begin{align*}
\langle A_\xi X,Y\rangle
&=\langle B(X,Y),\xi\rangle
=\langle B_0(X,Y),\xi_0\rangle+f\langle A^C_\eta X,Y\rangle\\
&=\langle A^{M/C}_{\xi_0}X+fSX,Y\rangle .
\end{align*}
For (iii), the Weingarten formula for the hypersurface $C$ gives
$\overline{\nabla}_X\eta=-A^C_\eta X$. Projecting onto the normal bundle of $M$ in $\Sph^n$
yields the desired identity. This projection vanishes identically precisely when
$(A^C_\eta X)^{\perp_C}=0$ for every $X\in TM$, or equivalently, when
$A^C_\eta(TM)\subseteq TM$. This proves (iii). Finally, (iv) follows by taking the trace of
(i).
\end{proof}

\begin{proposition}\label{prop:criterion}
Let $M^m\subset C$ be a connected submanifold that is minimal in $C$. Assume that the mean curvature vector field of $M^m$ in $\Sph^n$ is parallel. Set
\[
\tau:=\frac1m\operatorname{tr}_gS.
\]
Then $\tau$ is constant, and:
\begin{enumerate}
\item[(i)] if $\tau=0$, then $\overrightarrow{H}=0$, so $M$ is minimal and hence $p$-harmonic in $\Sph^n$;
\item[(ii)] if $\tau\neq0$, then $M$ is proper bi-$p$-harmonic in $\Sph^n$ if and only if
\begin{equation}\label{eq:criterion}
\operatorname{tr}_gB_0\bigl(\cdot,S\cdot\bigr)=0,
\qquad
\operatorname{tr}_g(S^2)=m\bigl(1-(p-2)\tau^2\bigr).
\end{equation}
\end{enumerate}
\end{proposition}

\begin{proof}
Since $M$ is minimal in $C$, Lemma~\ref{lem:comparison}(iv) gives $\overrightarrow{H}=\tau\eta$. A parallel vector field has constant norm, so $|\tau|$ is constant. As $M$ is connected, either $\tau\equiv0$ or $\tau$ is a nonzero constant. Assertion (i) is immediate. If $\tau\neq0$, then $\eta=\tau^{-1}\overrightarrow{H}$ is parallel in the normal bundle of $M$ in $\Sph^n$, and Lemma~\ref{lem:comparison}(iii) gives $A^C_\eta(TM)\subseteq TM$ and $S=A^C_\eta|_{TM}$.

By Theorem~\ref{thm:submanifold-criterion}, $M$ is bi-$p$-harmonic in $\Sph^n$ if and only if
\[
\operatorname{tr}_gB\bigl(\cdot,A_{\overrightarrow{H}}(\cdot)\bigr)
=m\bigl(1-(p-2)\tau^2\bigr)\overrightarrow{H}.
\]
Lemma~\ref{lem:comparison}(ii) gives $A_{\overrightarrow{H}}=\tau S$. Using Lemma~\ref{lem:comparison}(i) and an orthonormal frame $\{e_i\}$ of $TM$, we obtain
\begin{align*}
\operatorname{tr}_gB\bigl(\cdot,A_{\overrightarrow{H}}(\cdot)\bigr)
&=\tau\sum_{i=1}^mB(e_i,Se_i)\\
&=\tau\operatorname{tr}_gB_0\bigl(\cdot,S\cdot\bigr)
+\tau\sum_{i=1}^m\langle A^C_\eta e_i,Se_i\rangle\,\eta\\
&=\tau\operatorname{tr}_gB_0\bigl(\cdot,S\cdot\bigr)
+\tau\operatorname{tr}_g(S^2)\,\eta .
\end{align*}
Since $\overrightarrow{H}=\tau\eta$ and $\tau\neq0$, comparing the components normal to $M$ in $C$ and in the direction of $\eta$ gives \eqref{eq:criterion}. In this case $\overrightarrow{H}\neq0$, so bi-$p$-harmonicity is equivalent to proper bi-$p$-harmonicity.
\end{proof}

\begin{remark}\label{rem:CH}
The second equation in \eqref{eq:criterion} can be simplified. Note that
$\lambda_1\lambda_2=-1$. Since $A^C_\eta$ acts as $\lambda_j\operatorname{id}$ on $E_j$ for
$j=1,2$, it satisfies
\[
\big(A^C_\eta{}\big)^2-(\lambda_1+\lambda_2)A^C_\eta+\lambda_1\lambda_2\operatorname{id}=0
\qquad\text{on }TC.
\]
Consequently,
\[
\sum_{i=1}^m|A^C_\eta e_i|^2=m+m\tau(\lambda_1+\lambda_2).
\]
When $S=A^C_\eta|_{TM}$, the left-hand side is $\operatorname{tr}_g(S^2)$. Thus, for $\tau\neq0$, condition \eqref{eq:criterion} is equivalent to
\begin{equation}\label{eq:criterion-simple}
\operatorname{tr}_gB_0\bigl(\cdot,S\cdot\bigr)=0,
\qquad
(p-2)\tau+\lambda_1+\lambda_2=0.
\end{equation}
For $p=2$, the second condition reduces to $\lambda_1+\lambda_2=0$, which is equivalent to $a=b=1/\sqrt2$.
\end{remark}

We now apply this criterion to products of minimal submanifolds. Let $0\leq m_1\leq k$ and $0\leq m_2\leq l$, with $m:=m_1+m_2\geq1$. Choose connected minimal submanifolds
\[
M_1^{m_1}\subset\Sph^k(a),
\qquad
M_2^{m_2}\subset\Sph^l(b),
\]
where $M_i$ is a point if $m_i=0$, and set $M:=M_1\times M_2\subset C$.

\begin{theorem}\label{thm:products}
Let $p>1$ and let $M=M_1^{m_1}\times M_2^{m_2}\subset C$ be as above. Then $M$ is bi-$p$-harmonic in $\Sph^n$ if and only if one of the following holds:
\begin{enumerate}
\item[(a)] $m_1,m_2\geq1$ and
\[
a^2=\frac{m_1}{m},
\qquad\text{equivalently,}\qquad b^2=\frac{m_2}{m}.
\]
In this case $\overrightarrow{H}=0$, so $M$ is minimal in $\Sph^n$;
\item[(b)] the radii satisfy
\[
a^2=\frac{m+(p-2)m_1}{pm},
\qquad
b^2=\frac{m+(p-2)m_2}{pm}.
\]
In this case $M$ is proper bi-$p$-harmonic if and only if $m_1\neq m_2$. If $m_1=m_2$, then $a^2=b^2=\frac12$ and $M$ is minimal in $\Sph^n$.
\end{enumerate}
\end{theorem}

\begin{proof}
The product $M$ is minimal in $C$, and $B_0$ splits as
$B^{M_1/\Sph^k(a)}\oplus B^{M_2/\Sph^l(b)}$. Since $TM_1\subset E_1$ and $TM_2\subset E_2$, the operator $A^C_\eta$ preserves $TM$ and
\[
S|_{TM_1}=\lambda_1\operatorname{id},
\qquad
S|_{TM_2}=\lambda_2\operatorname{id}.
\]
Hence $\eta$ is parallel in the normal bundle of $M$ in $\Sph^n$ by Lemma~\ref{lem:comparison}(iii), and
\[
\overrightarrow{H}=\tau\eta,
\qquad
\tau=\frac{m_1\lambda_1+m_2\lambda_2}{m}.
\]
Moreover,
\[
\operatorname{tr}_gB_0\bigl(\cdot,S\cdot\bigr)
=\lambda_1\operatorname{tr}_gB^{M_1/\Sph^k(a)}
+\lambda_2\operatorname{tr}_gB^{M_2/\Sph^l(b)}=0
\]
by the minimality of $M_1$ and $M_2$. Thus, Proposition~\ref{prop:criterion} can be applied to each connected component of $M$.

If $\tau=0$, then $\overrightarrow{H}=0$ and $M$ is minimal in $\Sph^n$. In this case $m_1,m_2\geq1$ and
\[
m_1\frac{b}{a}=m_2\frac{a}{b}.
\]
Together with $a^2+b^2=1$, this gives $a^2=m_1/m$ and $b^2=m_2/m$, which is case (a).

If $\tau\neq0$, Remark~\ref{rem:CH} shows that $M$ is proper bi-$p$-harmonic if and only if
\[
(p-2)\tau+\lambda_1+\lambda_2=0.
\]
Substituting $\tau=(m_1\lambda_1+m_2\lambda_2)/m$ and setting
\[
\alpha:=m+(p-2)m_1,
\qquad
\beta:=m+(p-2)m_2,
\]
we obtain $\alpha\lambda_1+\beta\lambda_2=0$. Since $\lambda_1=b/a$ and $\lambda_2=-a/b$, this is equivalent to $\alpha b^2=\beta a^2$. Using $a^2+b^2=1$ and $\alpha+\beta=pm$ yields
\[
a^2=\frac{\alpha}{pm},
\qquad
b^2=\frac{\beta}{pm},
\]
which is case (b). Conversely, suppose that the radii are as in (b). Then
\[
\tau=\frac{m_1-m_2}{\sqrt{\alpha\beta}}.
\]
If $m_1\neq m_2$, then $\tau\neq0$, and \eqref{eq:criterion-simple} holds, so $M$ is proper bi-$p$-harmonic. If $m_1=m_2$, then $\alpha=\beta=pm/2$, $a^2=b^2=1/2$, and $\tau=0$. Hence $\overrightarrow{H}=0$, and $M$ is minimal in $\Sph^n$.
\end{proof}

\begin{corollary}\label{cor:special}
\begin{enumerate}
\item[(i)] Taking $m_1=k$ and $m_2=l$ in Theorem~\ref{thm:products} gives the proper bi-$p$-harmonic Clifford hypersurfaces of Example~\ref{ex-3-2}.
\item[(ii)] Taking $m_2=0$ gives $a^2=1-1/p$ and $b^2=1/p$, and recovers Theorem~\ref{main-theorem-1} for minimal submanifolds of $\Sph^k(a)\subset\Sph^{k+1}\subset\Sph^n$.
\item[(iii)] For $p=2$, case (b) becomes $a^2=b^2=1/2$. Thus, for arbitrary minimal
factors $M_1$ and $M_2$, the proper branch of Theorem~\ref{thm:products} recovers
\cite[Theorem 3.11]{Caddeo-Montaldo-Oniciuc2002}. Taking totally geodesic factors gives the
classical proper biharmonic Clifford hypersurfaces
\[
\Sph^{m_1}(1/\sqrt2)\times\Sph^{m_2}(1/\sqrt2),
\qquad m_1\neq m_2,
\]
of $\Sph^{m_1+m_2+1}$.
\end{enumerate}
\end{corollary}

\begin{remark}\label{rem:product-classics}
Theorem~\ref{thm:products} assumes that both factors are minimal in their respective sphere
factors. Its proper biharmonic specialization is therefore Theorem~3.11 of
\cite{Caddeo-Montaldo-Oniciuc2002}, rather than the general product criterion of
\cite[Theorem 3.13]{Caddeo-Montaldo-Oniciuc2002}, which also permits nonminimal factors.
\end{remark}

\begin{corollary}\label{cor:clifford-torus}
Let $p\neq2$, $k\neq l$, and let
\[
C_*:=\Sph^k(a_*)\times\Sph^l(b_*)\subset\Sph^n,
\]
where
\[
a_*^2=\frac{N+(p-2)k}{pN},
\qquad
b_*^2=\frac{N+(p-2)l}{pN},
\]
be the proper bi-$p$-harmonic Clifford hypersurface of Example~\ref{ex-3-2}. Let $M=M_1^{m_1}\times M_2^{m_2}\subset C_*$, with $m_1,m_2\geq1$ and $M_1,M_2$ minimal in their respective sphere factors. Then $M$ is proper bi-$p$-harmonic in $\Sph^n$ if and only if
\[
\frac{m_1}{m_2}=\frac{k}{l}.
\]
In this case $M$ is minimal in $C_*$ and $\overrightarrow{H}=H_C \eta\neq0$, where \(H_C\) denotes the mean curvature of \(C\) in \(\Sph^n\).
\end{corollary}

\begin{proof}
By Theorem~\ref{thm:products}, case (a) gives $\overrightarrow{H}=0$ and hence cannot yield a proper example. In case (b), since $p\neq2$, the identity
\[
\frac{m+(p-2)m_1}{pm}=\frac{N+(p-2)k}{pN}
\]
is equivalent to $m_1/m=k/N$, namely $m_1/m_2=k/l$. This condition implies $m_1\neq m_2$
because $k\neq l$, so Theorem~\ref{thm:products} gives properness. Finally, $M$ is minimal in
$C_*$ by construction. Its mean curvature vector in $\Sph^n$ therefore equals that of $C_*$,
which is nonzero when $k\neq l$.
\end{proof}

\begin{example}[Minimal in $C$ but not bi-$p$-harmonic in $\Sph^n$]\label{ex:obstruction}
Let $M=\Sph^k(a)\times\{v_0\}\subset C$ be a sphere factor. Then $M$ is totally geodesic in $C$ and is a small hypersphere $\Sph^k(a)\subset\Sph^{k+1}\subset\Sph^n$. By Theorem~\ref{main-theorem-1}, $M$ is proper bi-$p$-harmonic in $\Sph^n$ if and only if $a^2=1-1/p$. Thus, minimality in $C$ alone does not imply bi-$p$-harmonicity in $\Sph^n$.
\end{example}

We next show that the rigidity in Theorem~\ref{thm:parallel-equivalence} does not extend directly from small hyperspheres to Clifford hypersurfaces.

\begin{proposition}\label{prop:counterexample}
Let $p=5$, $n=4$, and
\[
C=\Sph^{1}\!\Bigl(\sqrt{\frac25}\Bigr)
\times\Sph^{2}\!\Bigl(\sqrt{\frac35}\Bigr)\subset\Sph^{4},
\]
which is the proper bi-$5$-harmonic Clifford hypersurface of Example~\ref{ex-3-2}. Let
\[
\Gamma=\left\{y=(y^1,y^2,y^3)\in\Sph^2(\sqrt{3/5})\subset\R^3:\ y^3=1/\sqrt5\right\}
\]
be the latitude circle of Euclidean radius $\sqrt{2/5}$, and put
\[
M:=\Sph^{1}(\sqrt{2/5})\times\Gamma\subset C.
\]
Then $M^2$ has parallel mean curvature vector field in $\Sph^4$ and is proper bi-$5$-harmonic in $\Sph^4$, but it is not minimal in $C$.
\end{proposition}

\begin{proof}
Set $a=\sqrt{2/5}$ and $b=\sqrt{3/5}$. Example~\ref{ex-3-2}, with $m=3$, $k=1$, and $p=5$,
shows that $C$ is proper bi-$5$-harmonic in $\Sph^4$. The circle $\Gamma$ is a small
hypersphere in $\Sph^2(b)$ of radius $r=\sqrt{b^2-(y^3)^2}=\sqrt{2/5}$. Its second
fundamental form is
\[
B^{\Gamma/\Sph^2(b)}(U,V)=\mu\ \langle U,V\rangle\,\nu,
\]
where $\nu$ is its unit normal in $\Sph^2(b)$ and its principal curvature is
$$\mu=\frac{\sqrt{b^2-r^2}}{rb}=\sqrt{\frac56}.$$
Since the $\Sph^1(a)$ factor is totally geodesic in $C$, the mean curvature of $M$ in $C$ is given by
\[
\overrightarrow{H}_0=h\nu,
\]
where $h=\frac{\mu}{2}=\frac12\sqrt{\frac56}\neq0.$
In particular, $M$ is not minimal in $C$.

The restriction of $A^C_\eta$ to $TM$ has eigenvalues $\lambda_1=b/a=\sqrt{3/2}$ on $T\Sph^1(a)$ and $\lambda_2=-a/b=-\sqrt{2/3}$ on $T\Gamma$. Hence
\[
\tau=\frac{\lambda_1+\lambda_2}{2}=\frac{1}{2\sqrt6},
\qquad
\overrightarrow{H}=h\nu+\tau\eta,
\qquad
H^2=h^2+\tau^2=\frac14 .
\]
The shape operator $A_{\overrightarrow{H}}$ has eigenvalues $\tau\lambda_1$ on
$T\Sph^1(a)$ and $h\mu+\tau\lambda_2$ on $T\Gamma$. Moreover, we obtain
\[
\operatorname{tr}_gB\bigl(\cdot,A_{\overrightarrow{H}}(\cdot)\bigr)
=\tau\lambda_1^2\,\eta
+(h\mu+\tau\lambda_2)(\mu\nu+\lambda_2\eta).
\]
On the other hand, since $m=2$, $p=5$, and $H^2=1/4$,
\[
m\bigl(1-(p-2)H^2\bigr)\overrightarrow{H}
=\frac12(h\nu+\tau\eta).
\]
The $\nu$-components agree because
\[
\mu(h\mu+\tau\lambda_2)
=\mu\left(\frac{5}{12}-\frac16\right)=\frac{\mu}{4}=\frac h2,
\]
and the $\eta$-components agree because
\[
\tau\lambda_1^2+\lambda_2(h\mu+\tau\lambda_2)
=\frac{3}{4\sqrt6}-\frac14\sqrt{\frac23}
=\frac{1}{4\sqrt6}=\frac{\tau}{2}.
\]
Thus, \eqref{bi-p-harmonic-sub-2} holds. Since $\overrightarrow{H}\neq0$, $M$ is proper bi-$5$-harmonic in $\Sph^4$.

Finally, $h$ and $\tau$ are constant, $\nu$ is parallel in the normal bundle of $\Gamma$ in $\Sph^2(b)$, and $\eta$ is parallel along $M$ because $A^C_\eta(TM)\subseteq TM$. Therefore, $\overrightarrow{H}=h\nu+\tau\eta$ is parallel in the normal bundle of $M$ in $\Sph^4$.
\end{proof}

The explicit example above is the lowest-dimensional member of the following general family.

\begin{proposition}\label{prop:latitude-family}
Let $k,l\geq1$ with $k\neq l$ and $l\geq2$, and set
\[
p:=l+1+\frac{l(l-1)}{k}>2,
\qquad
a^2:=\frac lp,
\qquad
b^2:=1-\frac lp .
\]
Then $C=\Sph^k(a)\times\Sph^l(b)$ is a proper bi-$p$-harmonic Clifford hypersurface of
$\Sph^{k+l+1}$. Let $\Gamma=\Sph^{l-1}(r)\subset\Sph^l(b)$ be the latitude sphere
$y^{l+1}=1/\sqrt p$, where
\[
r^2=b^2-\frac1p=\frac{l(l-1)}{kp},
\]
and set $M:=\Sph^k(a)\times\Gamma$. Then $M$ is proper bi-$p$-harmonic in
$\Sph^{k+l+1}$ with parallel mean curvature vector field, and is not minimal in $C$.
\end{proposition}

\begin{proof}
The assertion that $C$ is a proper bi-$p$-harmonic Clifford hypersurface of
$\Sph^{k+l+1}$ follows from Example~\ref{ex-3-2}. Put
\[
m:=k+l-1,\qquad D:=k+l^2-l,
\]
so that $b^2=D/(kp)$. Let $\mu>0$ be the principal curvature of the totally umbilical
hypersurface $\Gamma$ in $\Sph^l(b)$, with unit normal $\nu$. Then
\[
B^{\Gamma/\Sph^l(b)}(U,V)=\mu\ \langle U,V\rangle\nu,
\qquad
\mu^2=\frac{b^2-r^2}{r^2b^2}
=\frac{k(kl+k+l^2-l)}{l(l-1)D}.
\]
Since the first factor is totally geodesic in $C$, the mean curvature vector of $M$ in $C$ is
$\overrightarrow{H}_0=h\nu$, where
\[
h:=\frac{l-1}{m}\mu>0,
\qquad
h^2=\frac{k(l-1)(kl+k+l^2-l)}{lm^2D}.
\]
In particular, $M$ is not minimal in $C$.

Let $\lambda_1=b/a$ and $\lambda_2=-a/b$ be the two principal curvatures of $C$, as in
Lemma~\ref{lem:clifford-geometry}. Their restrictions to $TM$ give
\[
\begin{gathered}
(\lambda_1)^2=\frac{D}{kl},
\qquad
\lambda_1\lambda_2=-1,\\[2pt]
\tau:=\frac{k\lambda_1+(l-1)\lambda_2}{m},
\qquad
\tau^2=\frac{k^3}{lm^2D}.
\end{gathered}
\]
By Lemma~\ref{lem:comparison}, the mean curvature vector of $M$ in $\Sph^{k+l+1}$ is
\[
\overrightarrow{H}=h\nu+\tau\eta,
\qquad
H^2=h^2+\tau^2=\frac{k}{lm}.
\]
Consequently, $K:=1-(p-2)H^2=k/(lm)$.

The shape operator $A_{\overrightarrow{H}}$ has eigenvalues $\tau\lambda_1$ on the first
factor and $q:=h\mu+\tau\lambda_2$ on $T\Gamma$. Direct substitution of the displayed formulas
yields
\[
q=K,
\qquad
k\tau(\lambda_1)^2+(l-1)q\lambda_2=mK\tau.
\]
It follows that
\begin{align*}
\operatorname{tr}_gB\bigl(\cdot,A_{\overrightarrow{H}}(\cdot)\bigr)
&=(l-1)q\mu\,\nu+
\bigl(k\tau(\lambda_1)^2+(l-1)q\lambda_2\bigr)\eta\\
&=mK(h\nu+\tau\eta)
=m\bigl(1-(p-2)H^2\bigr)\overrightarrow{H}.
\end{align*}
Thus \eqref{bi-p-harmonic-sub-2} holds. Since $h>0$, the immersion is proper.

Finally, $h$ and $\tau$ are constant. The latitude normal $\nu$ is parallel along the product,
and $\eta$ is parallel because $A^C_\eta(TM)\subseteq TM$. Hence
$\nabla^{\perp}\overrightarrow{H}=0$, which completes the proof.
\end{proof}

\begin{remark}\label{rem:latitude-symmetry}
Proposition~\ref{prop:counterexample} is the case $(k,l)=(1,2)$ of
Proposition~\ref{prop:latitude-family}. Interchanging the two factors gives the analogous
family for $k\geq2$, with $p=k+1+k(k-1)/l$.
\end{remark}

\section{Concluding remarks}\label{sec:concluding}

The results of Sections~3--5 extend two basic constructions of proper biharmonic
submanifolds in spheres to the bi-$p$-harmonic setting: minimal submanifolds of a small
hypersphere, and products of minimal submanifolds contained in a Clifford hypersurface. Their
proper cases recover Theorems~3.5 and 3.11 of \cite{Caddeo-Montaldo-Oniciuc2002} when
$p=2$. Theorem~\ref{thm:isoparametric} shows that, within the isoparametric category, small
hyperspheres and Clifford hypersurfaces are the only sources of proper examples.

The two constructions behave differently. At the radius $\sqrt{1-1/p}$,
Theorem~\ref{thm:parallel-equivalence} gives a rigidity theorem under the parallel mean
curvature hypothesis. Theorem~\ref{thm:pseudo-umbilical-characterization} and
Corollary~\ref{cor:equality-case} provide the corresponding pseudo-umbilical and CMC equality
characterizations. By contrast, Propositions~\ref{prop:counterexample} and
\ref{prop:latitude-family} show that the rigidity statement fails for Clifford hypersurfaces.
Geometrically, the shape operator of a small hypersphere is scalar, whereas that of a Clifford
hypersurface has two distinct eigenvalues. Related biharmonic rigidity results for $p=2$ can be
found in \cite{Balmus-Montaldo-Oniciuc2008,Balmus-Oniciuc2012}.

These comparisons also indicate the limits of the present results. The unrestricted
inner-minimality
criterion of \cite[Theorem 3.9]{Caddeo-Montaldo-Oniciuc2002}, its general product criterion
\cite[Theorem 3.13]{Caddeo-Montaldo-Oniciuc2002}, and the broader classification under the
hypothesis of at most two distinct principal curvatures
\cite[Theorems 4.1 and 4.3]{Balmus-Montaldo-Oniciuc2008} require ideas beyond the parallel
mean curvature and isoparametric assumptions used here. Their bi-$p$-harmonic analogues remain
to be investigated.

\begin{question}\label{q1}
Let $p\neq2$, and let $C_*\subset\Sph^n$ be a proper bi-$p$-harmonic Clifford hypersurface.
Can one classify all connected submanifolds $M^m\subset C_*$ with parallel mean curvature
vector field in $\Sph^n$ that are proper bi-$p$-harmonic in $\Sph^n$? In particular, are they
exhausted by the products in Corollary~\ref{cor:clifford-torus} and the latitude products in
Proposition~\ref{prop:latitude-family}, together with the symmetric family in
Remark~\ref{rem:latitude-symmetry}?
\end{question}

\medskip
\noindent{\bf Data availability.} All data are included in the article.

\medskip
\noindent{\bf Declaration of generative AI use.} During the preparation of this manuscript,
the author used AI assistants for language editing, \LaTeX\ formatting, and assistance in
checking the presentation of mathematical arguments. The author reviewed and edited the
output and takes full responsibility for the final manuscript.

\end{document}